\documentclass[a4paper]{article}
\usepackage{fullpage}
\usepackage{amsmath}
\usepackage{amssymb}
\usepackage{amsthm}
\usepackage{graphicx}
\usepackage{bbm}
\usepackage{enumerate}
\usepackage{microtype}
\usepackage{tocbibind}
\usepackage{xcolor}
\usepackage{indentfirst}
\usepackage[none]{hyphenat}
\usepackage[colorlinks=true,urlcolor=blue,linkcolor=blue,plainpages=false,pdfpagelabels]{hyperref}
\allowdisplaybreaks

\newtheorem{theorem}{Theorem}[section]
\newtheorem{proposition}[theorem]{Proposition}
\newtheorem{lemma}[theorem]{Lemma}
\newtheorem{corollary}[theorem]{Corollary}
\newtheorem{remark}[theorem]{Remark}

\newtheorem{definition}[theorem]{Definition}

\newcommand{\N}{\mathbb{N}}

\newcommand{\R}{\mathbb{R}}

\newcommand{\eps}{\varepsilon}

\newcommand{\se}{\subseteq}

\newcommand{\wt}[1]{\widetilde{#1}}

\DeclareMathOperator{\sgn}{sgn}
\DeclareMathOperator{\Fix}{Fix}

\title{Metastability of the Picard iteration on the unit interval}
\author{Andrei Sipo\c s\\[2mm]
\footnotesize Research Center for Logic, Optimization and Security (LOS), Department of Computer Science,\\
\footnotesize Faculty of Mathematics and Computer Science, University of Bucharest,\\
\footnotesize Academiei 14, 010014 Bucharest, Romania\\[1mm]
\footnotesize Simion Stoilow Institute of Mathematics of the Romanian Academy,\\
\footnotesize Calea Grivi\c tei 21, 010702 Bucharest, Romania\\[2mm]
\footnotesize Email: andrei.sipos@fmi.unibuc.ro\\
}
\date{}

\begin{document}

\maketitle

\begin{center}
{\em Dedicated to Professor Ulrich Kohlenbach on the occasion of his 65th birthday}
\end{center}

\begin{abstract}
In the 1950s, W. A. Coppel showed that, for any continuous $f: [0,1] \to [0,1]$, the fact that $\Fix(f^{(2)}) = \Fix(f)$ is equivalent to the fact that, for any $x \in [0,1]$, the sequence $(f^{(n)}x)$ converges. We apply proof mining techniques to extract a rate of metastability from the proof of this result.


\end{abstract}

\section{Introduction}

A central problem in analysis is to find a fixed point of a self-mapping $f$ of a space $X$, and the set of those we shall denote as $\Fix(f)$. One of the oldest and most well-known results in this vein is the {\it Banach contraction principle}, stating that, if $(X,d)$ is a metric space and $f:X \to X$ is {\it contractive}, i.e. there is a $k \in [0,1)$ such that, for any $x$, $y \in X$, $d(f(x),f(y))\leq k\cdot d(x,y)$, then, for any sequence $(x_n)$ in $X$ which is a {\it Picard iteration}, i.e., for any $n \in \N$, $x_{n+1}=f(x_n)$, we have that $(x_n)$ converges to a fixed point of $X$. We may then wonder what happens when we relax the contractivity hypothesis and demand only that $f$ be continuous (so that the Picard iteration, if convergent, still has a fixed point as its limit). The most fruitful results that have been obtained with such a broad hypothesis (in nonlinear analysis, one usually imposes nonexpansivity or, at least, pseudo-contractivity) take place on the unit interval $[0,1]$, whose rigid structure may be productively exploited. For example, Hillam's 1976 result \cite{Hil76} states that a Picard iteration $(x_n)$ associated to a continuous $f: [0,1] \to [0,1]$ converges iff it is asymptotically regular, i.e. $(x_n - x_{n+1})$ converges to $0$. It is interesting to ask for which such functions we have that {\it all} Picard iterations converge. Clearly, a way for an iteration {\bf not} to converge would be to oscillate between two points, i.e. if we have an $x \in [0,1]$ such that $f(x) \neq x$, but $f(f(x))=x$. Thus, a necessary condition for an $f$ that `qualifies' would be that\footnote{In this paper, for all self-mappings $f$ and all $n \in \N$, we shall denote by $f^{(n)}$ the $n$-fold composition of $f$ with itself, so, in particular, $f^{(2)} = f \circ f$.} $\Fix(f^{(2)}) = \Fix(f)$. By a surprising theorem of Coppel \cite{Cop55} (written in 1954 and published in 1955; and rediscovered many times over the next few decades), it turns out that the condition just stated is in fact sufficient. We now state his result.

\begin{theorem}[{\cite[Main theorem]{Cop55}}]
Let $f: [0,1] \to [0,1]$ be continuous such that $\Fix(f^{(2)}) = \Fix(f)$. Let $(x_n)$ be a sequence in $[0,1]$ such that, for all $n \in \N$, $x_{n+1}=f(x_n)$. Then $(x_n)$ is convergent.
\end{theorem}

This paper -- like probably many others in this book -- belongs to {\it proof mining}, an applied subfield of mathematical logic -- first suggested by Georg Kreisel in the 1950s \cite{Kre} and then, in recent times, given maturity primarily by the school of Ulrich Kohlenbach -- a subfield which concerns itself with extracting additional -- usually quantitative -- information out of ordinary mathematical proofs. For more details on proof mining, one may consult Ulrich Kohlenbach's 2008 monograph \cite{Koh08}, his 2019 ICM survey \cite{Koh19}, or, as I have already suggested, the other papers in this collection.

One would expect that the quantitative information to be extracted out of the proof of a convergence theorem, like the above theorem of Coppel, would consist primarily of a {\it rate of convergence} -- or, equivalently, of Cauchyness -- an indicator of how fast the sequence converges. It is known, however, that even simple situations like the elementary monotone convergence theorem for real sequences do not admit uniform rates of convergence. One is then driven to replace the Cauchyness property, say, of a sequence $(x_n)$ in $[0,1]$, by the next best thing, namely the classically equivalent, but constructively distinct property expressed\footnote{Throughout this paper, we shall also use the interval notation for intervals of natural numbers, since it will be clear from the context which kind of interval is meant.} by
$$\forall \eps> 0\ \forall g: \N \to \N\ \exists N \in \N\ \forall i,\ j \in [N, N+g(N)]\ |x_i-x_j|\leq \eps,$$
which is notable for having been rediscovered in the 2000s by Terence Tao during his work in ergodic theory \cite{Tao08A}, and popularized through his blog \cite{Tao08}, where he treated the case of the monotone convergence theorem\footnote{I said `rediscovered', because even this monotone convergence case in itself had already been studied by Georg Kreisel in the 1950s, as it can be seen in the very paper \cite[pp. 49--50]{Kre} which introduced the program now known as proof mining.} and asked for suggestions for a proper name for the property. The name that ultimately stuck was {\bf metastability}, as suggested by Jennifer Chayes, and one may then speak of a `rate of metastability' as being an upper bound on the $N$ in the metastability statement, given in terms of the $\eps$ and the $g$ (and perhaps some other parameters of the problem at hand).

{\it The goal of this paper is to give a uniform and computable rate of metastability for Coppel's theorem.}

We have to mention here that the extraction of a rate of metastability for a theorem on the unit interval, namely Hillam's result mentioned above, has been previously done by Jaime Gaspar in his PhD thesis \cite{Gas11}. In a more recent paper \cite{Sip21}, we extended his arguments to other results. It is this paper of ours which is of interest here, since in its last section we also analyzed an unrelated proof of a theorem of Borwein and Borwein \cite{BorBor91}, also on the unit interval, and the resulting quantitative proof served as inspiration for the one we shall give below. For more insights on how the Borwein/Borwein proof was analyzed, one may consult our proof mining tutorial \cite{Sip24} delivered at Logic Colloquium 2024.

\section{Main results}

We begin by restating the known metastability result for monotone sequences, as well as proving a slight variant of it: both of them shall be used later, in the proof of our main theorem. In the following, for all $g: \N \to \N$, we define $\wt{g} : \N \to \N$, for all $n$, by $\wt{g}(n):=n+g(n)$. Note that, for all $g$ and $n$, $\wt{g}^{(n)}(0)\leq\wt{g}^{(n+1)}(0)$.

\begin{proposition}[Finite Monotone Convergence Principle, {\cite{Tao08}}]\label{fmcp}
Let $\eps>0$, $g:\N \to \N$. Let $(a_n)_{n=0}^{\wt{g}^{\left(\left\lceil\frac1\eps\right\rceil + 1\right)}(0)}$ be a finite monotone sequence in $[0,1]$. Then there is an $N \leq \wt{g}^{\left(\left\lceil\frac1\eps\right\rceil \right)}(0)$ with $\wt{g}(N) \leq\wt{g}^{\left(\left\lceil\frac1\eps\right\rceil + 1\right)}(0)$  such that, for all $i$, $j \in [N,\wt{g}(N)]$, $|a_i-a_j|\leq\eps$.
\end{proposition}

\begin{proof}
Assume w.l.o.g. that $(a_n)$ is nonincreasing. Assume that the conclusion is false, hence, in particular, for all $k \leq \left\lceil\frac1\eps\right\rceil$, $a_{\wt{g}^{(k)}(0)} - a_{\wt{g}^{(k+1)}(0)} > \eps$. Then
$$a_0 \geq a_0 - a_{\wt{g}^{\left(\left\lceil\frac1\eps\right\rceil + 1\right)}(0)} = \sum_{k=0}^{\left\lceil\frac1\eps\right\rceil} \left(a_{\wt{g}^{(k)}(0)} - a_{\wt{g}^{(k+1)}(0)} \right)> \left\lceil\frac1\eps\right\rceil\cdot\eps \geq 1,$$
a contradiction.
\end{proof}

This immediately gives us a uniform and computable rate of metastability for monotone sequences in the unit interval.

\begin{corollary}\label{mmcp}
Let $(a_n)$ be a monotone sequence in $[0,1]$. Then, for all $\eps>0$ and $g:\N\to\N$, there is an $N \leq \wt{g}^{\left(\left\lceil\frac1\eps\right\rceil \right)}(0)$ such that, for all $i$, $j \in [N,\wt{g}(N)]$, $|a_i-a_j|\leq\eps$.
\end{corollary}

We now prove the announced slight variant of the principle.

\begin{proposition}\label{fmcp-bin}
Let $\eps>0$, $g:\N \to \N$. Let $(a_n)_{n=0}^{\wt{g}^{\left(2\left\lceil\frac1\eps\right\rceil + 1\right)}(0)}$ be a finite sequence in $[0,1]$. Let $(\sigma_n)_{n=0}^{\wt{g}^{\left(2\left\lceil\frac1\eps\right\rceil + 1\right)}(0)} $ be a finite sequence in $ \{\pm1\}$ such that, for all $i \leq j$, if $\sigma_i=\sigma_j=1$, then $a_i \leq a_j$, and, if $\sigma_i=\sigma_j=-1$, then $a_i \geq a_j$.

Then there is an $N \leq \wt{g}^{\left(2\left\lceil\frac1\eps\right\rceil \right)}(0)$ with $\wt{g}(N) \leq\wt{g}^{\left(2\left\lceil\frac1\eps\right\rceil + 1\right)}(0)$  such that, for all $i$, $j \in [N,\wt{g}(N)]$ with $\sigma_i=\sigma_j$, $|a_i-a_j|\leq\eps$.
\end{proposition}

\begin{proof}
We will show that there is a $k \leq 2\left\lceil\frac1\eps\right\rceil$ such that, for all $i$, $j \in [\wt{g}^{(k)}(0), \wt{g}^{(k+1)}(0)]$ with $\sigma_i = \sigma_j$, $|a_i-a_j|\leq\eps$. Assume, towards a contradiction, the contrary, i.e. that, for each such $k$, there are $i<j$ in $[\wt{g}^{(k)}(0), \wt{g}^{(k+1)}(0)]$ with $\sigma_i = \sigma_j$ and $|a_i-a_j|>\eps$. Put
$$A:= \left\{ k \leq 2\left\lceil\frac1\eps\right\rceil \Bigg| \text{ there are $i<j \in [\wt{g}^{(k)}(0), \wt{g}^{(k+1)}(0)]$ with $\sigma_i = \sigma_j=1$ and $|a_i-a_j|>\eps$} \right\}$$
and
$$B:= \left\{ k \leq 2\left\lceil\frac1\eps\right\rceil \Bigg| \text{ there are $i<j \in [\wt{g}^{(k)}(0), \wt{g}^{(k+1)}(0)]$ with $\sigma_i = \sigma_j=-1$ and $|a_i-a_j|>\eps$} \right\}.$$
Since $A \cup B = \{0,\ldots,2\left\lceil\frac1\eps\right\rceil\}$, either $|A| > \left\lceil\frac1\eps\right\rceil$ or $|B| > \left\lceil\frac1\eps\right\rceil$.

Assume w.l.o.g. that $s := |A| > \left\lceil\frac1\eps\right\rceil$ and put the elements of $A$ to be, in increasing order, $k_1,\ldots,k_s$. For each $t \in [1,s]$, fix (the least) $i_t < j_t$ in $[\wt{g}^{(k_t)}(0), \wt{g}^{(k_t+1)}(0)]$ with $\sigma_{i_t} = \sigma_{j_t}=1$, so $a_{i_t} \leq a_{j_t}$, and $|a_{i_t}-a_{j_t}|>\eps$, so $a_{j_t}-a_{i_t}>\eps$.

We have that, for all $t \in [1,s-1]$, $\sigma_{j_t} = \sigma_{i_{t+1}}=1$ and $j_t \leq \wt{g}^{(k_t+1)}(0) \leq \wt{g}^{(k_{t+1})}(0) \leq i_{t+1}$, so $a_{j_t}\leq a_{i_{t+1}}$.

We may now write

$$a_{j_s} \geq a_{j_s} - a_{i_1} = \sum_{t=1}^s(a_{j_t} - a_{i_t}) + \sum_{t=1}^{s-1} (a_{i_{t+1}} - a_{j_t}) \geq \sum_{t=1}^s(a_{j_t} - a_{i_t}) \geq \eps \cdot s > \eps \cdot \left\lceil\frac1\eps\right\rceil \geq 1,$$
a contradiction.
\end{proof}

The metatheorems of proof mining usually require the hypotheses of the analyzed mathematical theorem to be in a (largely) purely universal form. In practice, this amounts to postulating additional `moduli' on which the extracted quantities may depend. For example, for continuity, one defines a {\it modulus of uniform continuity} for a function $f: [0,1] \to [0,1]$ as being a function $\omega : (0, \infty) \to (0,\infty)$ such that, for any $\eps >0$ and any $x$, $y \in [0,1]$ with $|x-y| \leq \omega(\eps)$, we have that $|f(x)-f(y)| \leq \eps$. Clearly, a function $f: [0,1] \to [0,1]$ has a modulus of uniform continuity if and only if it is uniformly continuous (and, by basic real analysis, if and only if it is continuous).

For the second hypothesis of Coppel's theorem, namely that the function $f$ satisfies $\Fix(f^{(2)}) = \Fix(f)$, i.e. that the function does not have `periodic' points, the customary thing to do is to `upgrade' this hypothesis into a more uniform one, referring to `approximate' periodicity. That is, we define a {\it modulus of non-periodicity} for a function $f: [0,1] \to [0,1]$ to be a function $\alpha : (0, \infty) \to (0,\infty)$ such that, for any $\eps >0$ and any $x \in [0,1]$ with $|f(f(x))-x| \leq \alpha(\eps)$, we have that $|f(x)-x| \leq \eps$. The curious thing, as per the following proposition, is that, for continuous functions, this is not in any way a more restrictive condition, as shown by a standard compactness argument.

\begin{proposition}
Let $f: [0,1]\to [0,1]$ be continuous. The following are equivalent:
\begin{itemize}
\item $\Fix(f^{(2)}) = \Fix(f)$;
\item for all $\eps >0$ there is a $\delta >0$ such that, for all $x \in [0,1]$ with $|f(f(x)) - x| \leq \delta$, $|f(x)-x| \leq \eps$;
\item $f$ admits a modulus of non-periodicity.
\end{itemize}
\end{proposition}

\begin{proof}
The equivalence between the second and third bullet point is immediate, by the axiom of choice. The second point implies the first point immediately, by taking $\eps$ as small as needed.

It remains to be shown that the first point implies the second point. Assume, towards a contradiction, that there is an $\eps>0$ such that, for all $\delta >0$, there is an $x \in [0,1]$ with $|f(f(x)) -x| \leq \delta$ and $|f(x)-x| > \eps$. In particular, for every $n \in \N$, fix an $x_n \in [0,1]$ such that $|f(f(x_n)) - x_n)| \leq \frac1{n+1}$ and $|f(x_n)-x_n| > \eps$. Take $(x_{n_k})$ to be a convergent subsequence of $(x_n)$ and put $l$ to be its limit. Using the continuity of $f$, we have, on one hand, that $|f(l)-l| \geq \eps$, and, on the other, that
$$0 \leq |f(f(x_{n_k})) - x_{n_k}| \leq \frac1{n_k+1} \to 0,$$
so $f(f(l)=l$, and therefore, by our hypothesis, $f(l)=l$, contradicting that $|f(l)-l| \geq \eps$.
\end{proof}

In the following, we shall use the sign function $\sgn : \R \to \{\pm1\}$ with the convention that $\sgn(0)=1$.

\begin{definition}
Let $(x_n) \subseteq [0,1]$.

We say that $(\sigma_n) \subseteq \{\pm1\}$ is the {\bf sign sequence} for $(x_n)$ if, for all $n$, $\sigma_n=\sgn(x_{n+1}-x_n)$ -- note that, for all $n$, if $\sigma_{n}=1$ (respectively $-1$), then $x_{n+1}-x_n \geq 0$ (respectively $\leq 0$).

We say that $(q_n) \subseteq \N \cup \{\infty\}$ is the {\bf switching sequence} for $(x_n)$ if, denoting by $(\sigma_n)$ the sign sequence for $(x_n)$, $q_0=0$ and, for all $n$, if $q_n=\infty$, then $q_{n+1}=\infty$, else, if there is a $k> q_n$ with $\sigma_k = -\sigma_{q_n}$, $q_{n+1}$ is the least such $k$, else $q_{n+1}=\infty$ -- note that, for all $n$ with $q_{n+1} < \infty$, we have that $\sigma_{q_{n+1}}=-\sigma_{q_n}$ and that, for all $l \in [q_n,q_{n+1})$, $\sigma_l=\sigma_{q_n}$.
\end{definition}

\begin{lemma}[{\cite[Preliminary theorem]{Cop55}}]\label{lem-cop}
Let $f: [0,1] \to [0,1]$ be continuous such that $\Fix(f^{(2)}) = \Fix(f)$. Let $x \in [0,1]$. If $f(x) > x$ (respectively $f(x)=x$, $f(x)<x$), then, for all $n \geq 1$, $f^{(n)}(x) >x$  (respectively $f^{(n)}(x)=x$, $f^{(n)}(x)<x$).
\end{lemma}

We may now express and prove our desired rate of metastability.

\begin{theorem}
Define, for any suitable $\eps$, $g$, $\omega$, $\alpha$, $m$, $n$:
\begin{align*}
h^g_m(n)&:=g(m+n)\\
P^{\eps,g}_0&:=0\\
P^{\eps,g}_{n+1}&:=P^{\eps,g}_n + \wt{g}(P^{\eps,g}_n) + \wt{h^g_{P^{\eps,g}_n}}^{\left(\left\lceil\frac1\eps\right\rceil+1\right)}(0) \\
j^{\eps,g}(n) &:= P^{\eps,g}_{n+2}  \\
\delta_{\eps,\omega,\alpha} &:= \min \left( \frac\eps8, \frac12\alpha\left(\frac\eps8\right), \omega\left( \frac12\alpha\left(\frac\eps8\right)\right)  \right)\\
B_{\eps,g,\omega,\alpha}&:= \wt{j^{\eps,g}}^{\left(2\left\lceil\frac1{\delta_{\eps,\omega,\alpha}}\right\rceil\right)}(0) + 2\\
\Psi_{\omega,\alpha}(\eps,g)&:=P^{\eps,g}_{B_{\eps,g,\omega,\alpha}}.
\end{align*}

Let $f: [0,1] \to [0,1]$. Let $\omega: (0, \infty) \to (0, \infty)$ be a modulus of uniform continuity for $f$ and $\alpha : (0, \infty) \to (0, \infty)$ be a modulus of non-periodicity for $f$.

Let $(x_n)$ be a sequence in $[0,1]$ such that, for all $n$, $x_{n+1}=f(x_n)$.

Let $\eps > 0$ and $g: \N \to \N$. Then there is an $N \leq \Psi_{\omega,\alpha}(\eps,g)$ such that, for all $i$, $j \in [N, \wt{g}(N)]$, $|x_i - x_j| \leq \eps$.
\end{theorem}

\begin{proof}
We may now drop $\eps$, $g$, $\omega$, $\alpha$ where they show up as indices or arguments. It is immediate that, for all $n$, $P_n \leq P_{n+1}$.

Let $(\sigma_n)$ be the sign sequence for $(x_n)$ and $(q_n)$ be the switching sequence for $(x_n)$. Note that:
\begin{itemize}
\item for all $r$, if $q_r < \infty$, then $q_r < q_{r+1}$;
\item for all $r$, $r \leq q_r$;
\item for all $r$, if $q_r < \infty$, then $(x_n)_{n\in[q_r,q_{r+1})}$ is monotone.
\end{itemize}

We distinguish two cases.\\[2mm]

{\bf Case I.} There is an $r \leq B$ with $q_r > P_r$. Take $r$ to be the minimal one having this property.\\[1mm]

Since $q_r > P_r \geq P_0 = 0$, we have that $r \geq 1$, so
$$q_r > P_r = P_{r-1} + \wt{g}(P_{r-1}) + \wt{h_{P_{r-1}}}^{\left(\left\lceil\frac1\eps\right\rceil+1\right)}(0) \geq P_{r-1} + \wt{h_{P_{r-1}}}^{\left(\left\lceil\frac1\eps\right\rceil+1\right)}(0).$$

By the minimality of $r$, we have that $q_{r-1} \leq P_{r-1}$, so
$$(x_{P_{r-1}+i})_{i=0}^{ \wt{h_{P_{r-1}}}^{\left(\left\lceil\frac1\eps\right\rceil+1\right)}(0)}$$
is a finite subsequence of the finite sequence $(x_n)_{n\in[q_{r-1},q_r)}$ and is thus monotone. By Proposition~\ref{fmcp}, there is an $N' \leq \wt{h_{P_{r-1}}}^{\left(\left\lceil\frac1\eps\right\rceil\right)}(0)$ such that, for all $i$, $j \in [P_{r-1} + N', P_{r-1} + N'+h_{P_{r-1}}(N')]$, $|x_i - x_j| \leq \eps$.

Put $N:=P_{r-1}+N'$. Then
$$N \leq P_{r-1}+ \wt{h_{P_{r-1}}}^{\left(\left\lceil\frac1\eps\right\rceil\right)}(0) \leq P_{r-1}+ \wt{h_{P_{r-1}}}^{\left(\left\lceil\frac1\eps\right\rceil + 1\right)}(0) \leq P_r \leq P_B = \Psi.$$
In addition,
$$h_{P_{r-1}}(N') = g(P_{r-1}+N') = g(N),$$
so, for all $i$, $j \in [N, \wt{g}(N)]$, $|x_i - x_j| \leq \eps$.\\[2mm]

{\bf Case II.} For all $r \leq B$, $q_r \leq P_r$.\\[1mm]

We apply Lemma~\ref{fmcp-bin} for $\delta$, $j$ and the finite sequences $(x_n)_{n=0}^{\wt{j}^{\left(2\left\lceil\frac1\delta\right\rceil + 1\right)}(0)}$ and $(\sigma_n)_{n=0}^{\wt{j}^{\left(2\left\lceil\frac1\delta\right\rceil + 1\right)}(0)}$ (the required hypothesis is verified using Lemma~\ref{lem-cop}).

So, there is a $T \leq \wt{j}^{\left(2\left\lceil\frac1\delta\right\rceil \right)}(0)$ with $\wt{j}(T) \leq\wt{j}^{\left(2\left\lceil\frac1\delta\right\rceil + 1\right)}(0)$  such that, for all $s$, $t \in [T,\wt{j}(T)]$ with $\sigma_s=\sigma_t$, $|x_s-x_t|\leq\delta$.

Note that $T \leq T+2 \leq \wt{j}^{\left(2\left\lceil\frac1\delta\right\rceil \right)}(0) +2 = B$, so, for all $r \leq T+2$, $q_r \leq P_r$. In particular, $T \leq q_T \leq P_T$ and 
$$T \leq q_T \leq q_{T+1}-1 < q_{T+1} \leq q_{T+2}-1 < q_{T+2} \leq P_{T+2} = j(T) \leq \wt{j}(T).$$

We have that $\sigma_{q_{T+1}-1}=\sigma_{q_T}$, $\sigma_{q_{T+2}-1} = \sigma_{q_{T+1}} = -\sigma_{q_T}$, and $\sigma_{q_{T+2}} = -\sigma_{q_{T+1}} = - (- \sigma_{q_T}) = \sigma_{q_T}$, so
$$|x_{q_{T+2}} - x_{q_{T+1}-1}| \leq\delta$$
and
$$|x_{q_{T+2}-1} - x_{q_{T+1}}| \leq\delta.$$

Put now $a:= x_{q_{T+2}-1}$, so $x_{q_{T+2}} = f(a)$, and $b:=x_{q_{T+1}-1}$, so $x_{q_{T+1}} = f(b)$. Thus, we have that
$$|f(a) -b| \leq \delta$$
and
$$|a-f(b) | \leq \delta.$$

Since
$$|a-f(b)| \leq \omega\left( \frac12\alpha\left(\frac\eps8\right)\right),$$
we have that
$$|f(a) - f(f(b))| \leq \frac12\alpha\left(\frac\eps8\right)$$
and
$$|b-f(f(b))| \leq |b-f(a)| + |f(a) - f(f(b)) | \leq \delta + \frac12\alpha\left(\frac\eps8\right) \leq \alpha\left(\frac\eps8\right),$$
so
$$|b-f(b)| \leq \frac\eps8$$
and
$$|a-b| \leq |a-f(b)| + |f(b)-b| \leq \delta + \frac\eps8 \leq \frac\eps4.$$

Put $N:=P_T \geq T$, so $N  \leq P_B = \Psi$ and $\wt{g}(N) = \wt{g}(P_T) \leq P_{T+1} \leq P_{T+2} \leq \wt{j}(T)$.

Let $i$, $j \in [N, \wt{g}(N)] \se [T, \wt{j}(T)]$. We will show that $|x_i - b| \leq \frac\eps2$. Since it will follow analogously that $|x_j - b| \leq \frac\eps2$, we shall obtain that $|x_i-x_j| \leq \eps$, the desired conclusion.

If $\sigma_i = \sigma_{q_T}$, then $\sigma_i=\sigma_{q_{T+1}-1}$. We know that $b=x_{q_{T+1}-1}$, and, since $i$ and $q_{T+1}-1$ belong to $[T, \wt{j}(T)]$, we have that $|x_i - b| \leq \delta \leq \frac\eps2$.

If $\sigma_i = -\sigma_{q_T}$, then $\sigma_i=\sigma_{q_{T+2}-1}$. We know that $a=x_{q_{T+2}-1}$, and, since $i$ and $q_{T+2}-1$ belong to $[T, \wt{j}(T)]$, we have that $|x_i - a| \leq \delta \leq \frac\eps4$, so $|x_i - b| \leq |x_i -a | + |a-b| \leq \frac\eps4 + \frac\eps4 = \frac\eps2$.
\end{proof}

\begin{remark}[{for logicians}]
We notice that an analysis of Lemma~\ref{lem-cop} (i.e. \cite[Preliminary theorem]{Cop55}) was not needed for the purpose of obtaining a rate of metastability, and thus an explanation is in order. Generally, purely universal lemmas need not be further analyzed as they do not carry computational content. This lemma, however, is not purely universal, and its analysis could produce valuable results, e.g. a modulus of `$n$-non-periodicity' for $n > 2$. However, what is relevant here is that the way it shows up in the final proof is only via a purely universal consequence of it, namely that, for any $x$ and any $n$, if $x < f(x)$, then $x \leq f^{(n)}(x)$, thus explaning the irrelevance of its proof.
\end{remark}

\section{Reflections}

This is likely to be my last mathematical paper not using AI.

Unlike art, which has a strong component of self-expression, mathematics is generally thought to be less dependent on the practitioner, and thus the success of AI in this field encounters less (but is not completely without) controversy. Still, it may be spoken of an individual `taste' in the kind of results one pursues, and I might say that I always preferred `simpler' results that one can explain easily but where, nevertheless, something non-trivial may be said to happen. I usually gave my analysis of the Borwein/Borwein result in \cite{Sip21} as an example, and this is the reason why I chose it for my tutorial \cite{Sip24}, but the result in this paper, I might say, is `even more so', and I am glad that I managed to discover my, let's say, `ideal' kind of proof mining result for this volume dedicated to Ulrich Kohlenbach, a person to whom I owe so much of my mathematical development.

Happy birthday, Ulrich!

\end{document}